\documentclass[11pt,reqno]{amsart}

\usepackage{amssymb, amscd, amsmath, amsthm, float, graphicx,
  enumerate, fullpage, mathrsfs
}

\usepackage[utf8]{inputenc}    
\usepackage[T1]{fontenc}

\newcommand{\hide}[1]{}

\usepackage[colorlinks]{hyperref}
\renewcommand{\MRhref}[2]{\href{https://mathscinet.ams.org/mathscinet-getitem?mr=#1}{#2}}

\usepackage[capitalise,nameinlink,noabbrev]{cleveref}

\renewcommand{\phi}{\varphi}

\renewcommand{\bar}{\overline}
\renewcommand{\tilde}{\widetilde}

\renewcommand{\leq}{\leqslant}

\renewcommand{\geq}{\geqslant}

\renewcommand{\to}{\longrightarrow}

\DeclareMathOperator{\cok}{cok}

\DeclareMathOperator{\depth}{depth}

\DeclareMathOperator{\e}{e}
\DeclareMathOperator{\End}{End}

\DeclareMathOperator{\Ext}{Ext}

\DeclareMathOperator{\Hom}{Hom}

\DeclareMathOperator{\im}{im}

\DeclareMathOperator{\Mat}{Mat}
\DeclareMathOperator{\MCM}{MCM}

\DeclareMathOperator{\rad}{rad}

\DeclareMathOperator{\Spec}{Spec}

\renewcommand{\mod}{\operatorname{mod}}

\newcommand{\m}{{\mathfrak{m}}}

\newcommand{\p}{{\mathfrak{p}}}

\newif\ifmusix
\IfFileExists{musixtex.tex}{\musixtrue}{}
\IfFileExists{musixtex.sty}{\musixtrue}{}

\ifmusix

\else
\fi

\newcommand{\calf}{{\mathcal F}}

\theoremstyle{plain}
\newtheorem{theorem}{Theorem}

\newtheorem{prop}[theorem]{Proposition}

\newtheorem{lemma}[theorem]{Lemma}

\newtheorem{cor}[theorem]{Corollary}

\newtheorem*{conjecture*}{Conjecture}
\newtheorem*{theorem*}{Theorem}
\newtheorem*{prop*}{Proposition}

\theoremstyle{definition}
\newtheorem*{ack*}{Acknowledgements}

\newtheorem{definition}[theorem]{Definition}

\newtheorem{remark}[theorem]{Remark}
\newtheorem*{notation*}{Notation}

\newtheorem{sit}[theorem]{}

\numberwithin{theorem}{section}
\numberwithin{equation}{section}

\crefname{cor}{Corollary}{Corollaries}
\crefname{lem}{Lemma}{Lemmas}
\crefname{prop}{Proposition}{Propositions}

\hypersetup{pdfauthor={},pdftitle={Extensions of MCM modules and the singular locus},pdfcreator={},pdfproducer={}}
\begin{document}

\title[Extensions of MCM modules]{%
Extensions of maximal Cohen-Macaulay modules and the singular locus}

\author{Graham J. Leuschke}
\email{gjleusch@syr.edu}
\address{Syracuse University}


\date{\today}



\begin{abstract}
  Let $(R,\m,k)$ be a Henselian Cohen-Macaulay local ring and let $U$ and $V$ be indecomposable
  maximal Cohen-Macaulay $R$-modules. We show that every nonzero element sufficiently deep in
  the $\m$-adic filtration of $\Ext_R^1(U,V)$ has indecomposable middle term, and that elements
  of sufficiently large but different orders have non-isomorphic middle terms.  By considering
  extensions of $U^n$ by $V^n$, we show that if the singular locus of $R$ has dimension at
  least two, then $R$ has unbounded CM type, and that if in addition $R$ has an algebraically
  closed coefficient field then $R$ has wild CM type.
\end{abstract}

\maketitle

\section{Introduction}\label{sect:intro}

Let $(R, \m, k)$ be a commutative Noetherian local ring. Recall that a non-zero finitely
generated $R$-module $M$ is \emph{maximal Cohen-Macaulay (MCM)} if $\depth M = \dim R$. A
natural way to construct new MCM modules is as extensions of old ones. If the end terms of a
short exact sequence are chosen to be MCM, then the Depth Lemma implies that the middle term is
as well. The difficulty, from the point of view of representation theory, is to decide whether
the new MCM module in the middle is genuinely new. In particular we would like to have methods to determine
when the middle term is indecomposable, and when two middle terms are isomorphic. If we have
suitable criteria for both, we can hope to construct infinitely many non-isomorphic MCM
modules, or MCM modules of unbounded rank or multiplicity, or parametrized families of such, or
even unparametrizable families.

For the rest of the introduction assume that $R$ is Henselian and Cohen-Macaulay.  In this
paper we study extensions of fixed indecomposable MCM modules $U$ and $V$. Set
$E = \Ext_R^1(U,V)$, and consider extensions
\[
  0 \to V \to M \to U \to 0
\]
which are ``deep'' in the $\m$-adic filtration on $E$. We find remarkable control over the
middle terms of such extensions.  

\begin{theorem}
  [\cref{prop:deep}]\label{thm:deep-intro}
  There exists $c \geq 0$ so that every non-zero class in $\m^{c+1}E$ has
  indecomposable middle term.  Furthermore, non-zero classes in $E$ of different $\m$-adic orders
  $\geq c+1$ have non-isomorphic middle terms.
\end{theorem}

It follows (\cref{cor:fixed-ends}) that if $R$ is a Henselian Cohen-Macaulay local ring with a
non-isolated singularity, then there are fixed indecomposable MCM modules $U$ and $V$ so that 
infinitely many pairwise non-isomorphic indecomposable MCM modules appear as middle terms of
extensions of $U$ by $V$.

The indecomposables provided by \cref{thm:deep-intro} all have the same multiplicity, namely
$\e_R(U) + \e_R(V)$, since multiplicity is additive on short exact sequences. To construct
indecomposable modules of arbitrarily large multiplicity we consider extensions of $U^n$ by
$V^n$.  Put $A=\End_R(U)$ and $B=\End_R(V)$. Recall that $E$ is a $B$-$A$-bimodule, with $B$
acting by pushout and $A$ by pullback.

\begin{theorem}
  [\cref{thm:A}]\label{thm:A-intro}
  Suppose that for arbitrarily large $q$ the $B$-$A$-subbimodules of $\m^q E$
  are not linearly ordered by inclusion. Then for every $n \geq 1$ there is a short exact
  sequence
  \[
    0 \to V^n \to M_n  \to U^n \to 0
  \]
  with $M_n$ indecomposable. In particular, $R$ has unbounded CM type, that is, there is no
  global bound on the multiplicities of indecomposable MCM $R$-modules.
\end{theorem}

The hypothesis of \cref{thm:A-intro} is satisfied whenever $\dim E \geq 2$
(\cref{cor:large}). Applied to indecomposable summands of syzygies of $R/\p$, where $\p$ is a
prime such that $R_\p$ is not regular, this gives the next result.

\begin{theorem}
  [\cref{thm:B}]
  Suppose $R$ has bounded CM type. Then the singular locus of $R$ is at most one-dimensional,
  that is, $R_\p$ is a regular local ring for every $\p \in\Spec R$ with $\dim R/\p > 1$. 
\end{theorem}

There are several other results relating the dimension of the singular locus to the
representation type of $R$. For example, if $R$ has \emph{finite CM type}, that is, there are
only finitely many indecomposable MCM modules up to isomorphism, then $R$ has at most an
isolated singularity~\cite{Auslander:isolsing, Huneke-Leuschke:2002}.  If $R$ has
\emph{countable CM type}, and is excellent and satisfies countable prime avoidance, then the
singular locus is at most one-dimensional~\cite{Huneke-Leuschke:countable}. The same conclusion
holds if $R$ has \emph{finite $\mathsf{CM}_+$ type}, that is, if there are only finitely many
isomorphism classes of indecomposable MCM modules which are not locally free on the punctured
spectrum~\cite[Cor.~4.3(1)]{Kobayashi-Lyle-Takahashi:2020}. For complete hypersurface
singularities of bounded CM type in characteristic different from two, the same dimension bound
follows from the classification in~\cite[Thms.~1.1 and~3.1(3)]{Leuschke-Wiegand:hyperbrt}.

If $\dim \Ext_R^1(U,V) \geq 2$, the same construction that gives indecomposable MCM modules of
arbitrarily large multiplicity can, with a bit more work, be used to encode pairs of
matrices up to simultaneous similarity.
    
\begin{theorem}
  [\cref{thm:D}]\label{thm:D-intro}
  Let $R$ be a Henselian CM local ring with coefficient field $k$. Let
  $U$ and $V$ be indecomposable MCM $R$-modules with endomorphism rings $A$ and $B$,
  respectively, and assume that the natural maps from $k$ to $A/J_A$ and $B/J_B$ are
  isomorphisms.  Suppose that $\dim \Ext_R^1(U,V) \geq 2$. Then there exists a representation embedding
  \[
    \mod_{\textrm{fd}}k \langle x,y\rangle \to \MCM(R)\,
  \]
  taking $n$-dimensional modules to extensions of $U^n$ by $V^n$. In particular, if $k$ is
  algebraically closed and the singular locus of $R$ has dimension at least $2$, then $R$ has
  wild CM type.
\end{theorem}

\cref{thm:D-intro} resolves an algebraic version of a conjecture of
Drozd~\cite[Conj.~14.1(3)]{Drozd:2000} and
Drozd-Greuel-Kashuba~\cite[Conj.~8.1(3)]{Drozd-Greuel-Kashuba:2003}.

\medskip

We say a few words about the proofs. Our construction of indecomposable modules goes back to
Higman~\cite{Higman:1954}, Heller and Reiner~\cite{Heller-Reiner:1961}, and
Warfield~\cite{Warfield:1970}. For example, let $R = S[z]/(z^2)$, where $S$ is a CM local ring
of dimension at least $2$, and let $x, y$ be part of a system of parameters for $S$.
In~\cite{Leuschke-Wiegand:BOOK} we showed that the middle term of the extension of $S^n$ by
$S^n$ corresponding to
\[
  yI_n + x H_n \in \Ext_R^1(S^n,S^n) \cong \Mat_n(S)\,,
\]
is indecomposable, where $I_n$ is an identity matrix and $H_n$ is the $n \times n$ Jordan block
with eigenvalue $0$. The same matrix appears in the construction of indecomposable modules over
local rings with square-zero maximal ideal in~\cite{Hassler-Karr-Klingler-Wiegand:2006}. Hassler-Wiegand~\cite[Thm~15.3.3]{Hassler-Wiegand:2006} use a similar
construction to build indecomposable modules as extensions of MCM modules by modules of finite
length; see also Crabbe-Striuli~\cite[Thm~2.4]{Crabbe-Striuli:2009}.

In these examples every endomorphism of the middle term preserves the given
submodule. In the first example the submodule is the kernel of multiplication by $z$, and in
the Hassler-Wiegand paper it is the submodule of elements annihilated by some power of $\m$.  In our setting,
this need not be the case: endomorphisms of the middle term (idempotents corresponding to
non-trivial direct sum decompositions, say, or isomorphisms) need not preserve the inclusion of $V^n$.  In
\cref{sect:maps} we show that if the extension class $\xi$ lies sufficiently deep in the
$\m$-adic filtration, then every endomorphism of its middle term can be approximated by an
endomorphism of $V^n\oplus U^n$ whose diagonal blocks $p$ and $s$ satisfy
\[
  p\xi \equiv \xi s \pmod{\m^{2q-c}\Mat_n(E)}
\]
whenever $\xi \in \Mat_n(\m^q E)$ and $q>c$. The Artin-Rees Lemma allows us to choose $c$
independent of $n$.

Now suppose that the sub-bimodules of $\m^q E$ are not linearly ordered for $q \gg 0$. We show
in~\cref{lem:two-simples} that for arbitrarily large $q$ the bimodule $\m^q E/\m^{q+2} E$ has a
subquotient which is a direct sum of two simple bimodules. Lifting a non-zero element of each
summand to elements $\alpha, \beta \in\m^q E$, we can imitate the construction above with
\[
  \xi = \alpha I_n + \beta H_n\,.
\]
The point is that for $q$ large enough the error in our approximation dies in the subquotient,
allowing to compare coefficients of $\alpha$ and $\beta$.

\subsection*{Methodology}

The results of this paper were developed in conversation with two AI systems, ChatGPT (OpenAI)
and Claude (Anthropic), models including GPT 6.1 Sol, GPT 6.3~Astra, Claude Sonnet 5.5, and
Claude Opus 5.5.

I supplied the construction over $S[z]/(z^2)$ from my work with Wiegand as a starting point for
the investigation. In response to my request for strategies in higher dimensions, ChatGPT
suggested the bound on the singular locus as an intermediate objective.  I identified the
connection with my work with Huneke, which supplies both the precedent for this objective and
the argument of \cref{lem:singular-pair}.

In an earlier investigation, I had selected the hypersurface
$R=S[[x,y]]/(xy)$, with $S$ regular, as a test case.
Claude established the indecomposability of suitable extensions
of $(R/yR)^n$ by $(R/xR)^n$, using an equation between diagonal
blocks similar to the one in \cref{lem:residue-eqns}.

ChatGPT proposed generalizing the construction from my work with Wiegand by using the
Artin--Rees Lemma to compare homomorphisms between middle terms with endomorphisms of
$V^n\oplus U^n$, uniformly in $n$. Its original proofs heavily used associated graded rings and
modules. I steered it away from these techniques and it subsequently developed the comparison
through free resolutions and the use of subquotients annihilated by both radicals. This led to
\cref{prop:deep}, including the distinction between classes of different orders, the linear
ordering of subbimodules underlying \cref{thm:A}, and the broader hypotheses of the
singular-locus theorem. ChatGPT drafted portions of several proofs.

I subjected the arguments to independent examination by Claude, which identified gaps involving
the identifications modulo $\m$, idempotents, the case $U \cong V$, and the local-ness of
endomorphism rings. Claude also drafted \cref{lem:radicals} and examined my manuscript for
mathematical errors, and ChatGPT subsequently prepared a pre-submission priority report.  I used both
systems in investigating the literature and checking references, including those concerning the
conjectures of Drozd and Drozd--Greuel--Kashuba.

I determined the scope and organization of the paper, chose the formulation of its principal
results, including \cref{prop:deep,thm:A,thm:B,thm:D}, and wrote the manuscript, incorporating or rewriting portions
drafted by the two systems.  I have checked all the arguments and references and take
responsibility for them.  

\subsubsection*{Data availability.}
No research data are required to verify the results of this paper.


\section{Maps of middle terms}\label{sect:maps}

In this section let $(R, \m, k)$ be an arbitrary Noetherian local ring. For finitely generated
$R$-modules $U$ and $V$, we set
\[
  E = \Ext_R^1(U,V)\,.
\]
Elements of $E$ are equivalence classes of short exact sequences
\[
  \xi\colon \quad 0 \to V \to M_\xi \to U \to 0\,;
\]
two such extensions are equivalent if there is an isomorphism of short exact sequences inducing
the identity on both $U$ and $V$. It follows that the middle term $M_\xi$ is determined up to
isomorphism by $\xi$, but non-equivalent extensions may have isomorphic middle terms.

The endomorphism rings $A = \End_R(U)$ and $B= \End_R(V)$ act on $E$ by pullbacks and pushouts,
respectively, turning $E$ into a $B$-$A$-bimodule.  Explicitly, for $a \in A$, $b \in B$, and
$[\xi] \in E$, we write $b[\xi] = [b_*\xi]$ for the pushout and $[\xi]a = [a^*\xi]$ for the
pullback. Sometimes we drop the brackets if no confusion is likely.

Fix once and for all minimal free resolutions $P$ and $Q$ of $U$ and $V$, respectively, with
differentials $d^P$ and $d^Q$ and augmentations $\pi_P \colon P \to U$, $\pi_Q \colon Q \to
V$. The first lemma is a version of the Horseshoe Lemma in which the $\m$-adic order of the
extension class is tracked by the entries of the differentials. 

\begin{lemma}
  \label{lem:numgens}
  Given an extension
  \[
    \xi: \quad 0 \to V \to M_\xi \to U \to 0
  \]
  as above, with $\xi \in \m^q E$, there is a free resolution $F^\xi$ of $M_\xi$ with differentials
  \[
    D^\xi_i =
    \begin{bmatrix}
      d^Q_i & z^\xi_i \\
      0 & d^P_i
    \end{bmatrix}
  \]
  where the entries of $z^\xi_i \colon P_i \to Q_{i-1}$ all lie in $\m^q$, and
  $\pi_Q z^\xi_1 \colon P_1 \to V$ is a cocycle representing $\xi$.  In particular
  \[
    d^Q z^\xi + z^\xi d^P=0\,.
  \]
  If $q \geq 1$, this resolution is minimal, hence we have an equality of Betti numbers
  \[
    \beta_i^R(M_\xi) = \beta_i^R(U) + \beta_i^R(V)
  \]
  for all $i \geq 0$.
\end{lemma}

\begin{proof}
  For each element $e_j$ of  a finite generating set for $E$, take a cocycle $\zeta_j \colon P_1
  \to V$ representing it. 
  Since $Q$ is a resolution of $V$ and the $P_i$ are free, the
  comparison theorem gives maps $y_i \colon P_i \to Q_{i-1}$ with $\pi_Q y_1 = \zeta_j$ and
  $d^Q_{i-1} y_i = y_{i-1} d^P_i$ for $i \geq 2$. Put $z_{j,i} = (-1)^{i-1} y_i$. Then
  $\pi_Q z_{j,1} = \zeta_j$ and $d^Q_{i-1} z_{j,i} + z_{j,i-1} d^P_i = 0$.

  Write $\xi = \sum_j r_j e_j$ with $r_j \in \m^q$, and put $z^\xi_i = \sum_j r_j z_{j,i}$.
  The entries of $z^\xi_i$ lie in $\m^q$, the displayed identity holds, and $\pi_Q z^\xi_1$
  represents $\xi$.

  The upper right block of $D^\xi_{i-1} D^\xi_i$ is
  $d^Q_{i-1} z^\xi_i + z^\xi_{i-1} d^P_i = 0$, and the other blocks vanish since $Q$ and $P$
  are complexes, so $F^\xi$ is a complex. It contains $Q$ as a subcomplex with quotient
  complex $P$. The long exact sequence in homology shows that $F^\xi$ is acyclic, and that
  $\cok D^\xi_1$ is an extension of $U$ by $V$. Its class is represented by
  $\pi_Q z^\xi_1$, up to a sign that depends only on the identification of
  $\Ext^1_R(U,V)$ with cohomology. A class and its negative have isomorphic middle terms, so
  $\cok D^\xi_1 \cong M_\xi$; we normalize the identification so that the sign is $+$.

  If $q \geq 1$, every entry of every $D^\xi_i$ lies in $\m$, since $P$ and $Q$ are minimal.
\end{proof}

Set $W = V \oplus U$.  The recipe in the Lemma above, taking $\xi$ to be
the split extension and the chain map $z$ to be zero in every component, gives the obvious resolution
\(
  F = Q \oplus P
\)
of $W = V \oplus U$, with differential $D = d^Q  \oplus d^P$, that is,
\[
  D_i =
  \begin{bmatrix}
    d^Q_i & 0\\ 
    0 & d^P_i
  \end{bmatrix}\,.
\]
We note that $F$ and $F^\xi$ have exactly the same underlying free modules.

When we write $W^n$ for a direct sum of $n$ copies of $W$, we will mean the specific order of
summands $W^n = V^n \oplus U^n$.  Following~\cite{Rahmati-Striuli-Wiegand:2016}, we regard
$\Ext^1_R(W^n,W^n)$ as a bimodule of $2\times 2$ block matrices
\[
  \begin{bmatrix}
    \Ext^1_R(V^n,V^n) & \Ext^1_R(U^n,V^n) \\
    \Ext^1_R(V^n,U^n) & \Ext^1_R(U^n,U^n)
  \end{bmatrix}
\]
and identify $\Mat_n(E)$ with the upper right-hand corner.

A homomorphism between the middle terms of two extensions need not give a morphism of exact
sequences. Recall that a pair of endomorphisms $p$ of $V^n$ and $s$ of $U^n$ extends to a
morphism of extensions $\xi \to \eta$ if and only if $p\xi=\eta s$. We will see that if $\xi$
and $\eta$ lie sufficiently deep in the $\m$-adic filtration, then any homomorphism
$M_\xi \to M_\eta$ can be approximated by an endomorphism of $V^n\oplus U^n$ whose diagonal
blocks satisfy this equation modulo a high power of $\m$.  We first need two applications of
the Artin-Rees Lemma, and we take care to ensure that the constants are independent of $n$. We
adapt Guralnick's proof of the lifting theorem~\cite[Theorem A]{Guralnick:1985} for the first
of the two.

\begin{lemma}
  \label{lem:AR}
  Put $F = Q \oplus P$, with differential $D = d^Q \oplus d^P$, so that $F$ is a minimal free
  resolution of $W = V \oplus U$. Define
  \[
    \delta \colon \End_R(F_0) \oplus \End_R(F_1) \to \Hom_R(F_1,F_0)\,, \qquad
    \delta(s,t) = sD_1 - D_1 t\,,
  \]
  and let $Z^1 = \ker\bigl(D_2^* \colon \Hom_R(F_1,W) \to \Hom_R(F_2,W)\bigr)$ be the module of
  cocycles. There are integers $c_0, c_1 \geq 0$, depending only on $U$, $V$ and the fixed
  resolutions, such that:
  \begin{enumerate}[\quad(a)]
  \item if $N \geq c_0$ and $\delta(\phi_0,\phi_1) \in \m^N \Hom_R(F_1,F_0)$, then
    $\delta(\phi_0,\phi_1) = \delta(s,t)$ for some
    $(s,t) \in \m^{N-c_0}\bigl(\End_R(F_0) \oplus \End_R(F_1)\bigr)$;
  \item if $N \geq c_1$, then every cocycle in $Z^1 \cap \m^N \Hom_R(F_1,W)$ represents a class
    in $\m^{N-c_1} \Ext^1_R(W,W)$.
  \end{enumerate}
  Moreover, (a) and (b) hold with the same $c_0$ and $c_1$ when $F$, $W$, $\delta$ and $Z^1$ are
  replaced by their analogues for $W^n$, for every $n \geq 1$.
\end{lemma}

\begin{proof}
  Apply the Artin-Rees Lemma to $\im\delta \subseteq \Hom_R(F_1,F_0)$ to get $c_0$, and to
  $Z^1 \subseteq \Hom_R(F_1,W)$ to get $c_1$. For (b), use that $Z^1 \to \Ext^1_R(W,W)$ is
  surjective and $R$-linear.

  For $W^n$ the maps $\delta$ and $D_2^*$ are just direct sums of $n^2$ copies of the
  corresponding maps for $W$, after a suitable ordering of the summands. Thus we can apply (a)
  and (b) entrywise, with the same constants $c_0$ and $c_1$.
\end{proof}

For each $n \geq 1$ and each non-zero $\xi \in \Mat_n(\m E)$, choose a minimal free resolution
$F^\xi$ of $M_\xi$ as in \cref{lem:numgens}, taking $q$ to be the $\m$-adic order of $\xi$. For
$\xi=0$ take the split resolution $F=Q^n\oplus P^n$. Since these resolutions are minimal and
have the same underlying free modules, their augmentations give identifications
\[
  M_\xi/\m M_\xi \cong F_0/\m F_0 \cong W^n/\m W^n\,.
\]
We fix these identifications once and for all. When we say that maps
$f \colon M_\xi \to M_\eta$ and $g \colon W^n \to W^n$ agree modulo $\m$, we mean that they
induce the same map under these identifications.

\begin{lemma}
  \label{lem:comparison}
  There is an integer $c \geq 0$ depending only on $U$ and $V$ so that for all $n \geq 1$, all
  $q > c$, all extensions $\xi, \eta$ of $U^n$ by $V^n$ such that $\xi, \eta \in \Mat_n(\m^q
  E)$, and all $R$-linear maps $f \colon M_\xi \to M_\eta$, there exists an $R$-linear map $g
  \in \End_R(W^n)$ so that $g$ and $f$ agree modulo $\m$  and
  \[
    g \xi - \eta g \in \m^{2q-c} \Ext_R^1(W^n,W^n)\,.
  \]
\end{lemma}

\begin{proof}
  Let $c_0$ and $c_1$ be as in \cref{lem:AR}, and set $c = c_0 + c_1$. Fix $n$, and let $F$,
  $D$, $\delta$ and $Z^1$ be as in the statement of \cref{lem:AR} for $W^n$. Thus $F_i = Q_i^n \oplus P_i^n$, and we regard
  $\xi$ and $\eta$ as elements of $\Ext^1_R(W^n,W^n)$ via the upper right-hand corner.

  The chosen minimal free resolutions $F^\xi$ and $F^\eta$ have the same underlying free
  modules as $F$, with differentials
  \[
    D^\xi =
    \begin{bmatrix} d^Q & z^\xi \\ 0 & d^P\end{bmatrix}\,,\qquad
    D^\eta =
    \begin{bmatrix} d^Q & z^\eta \\ 0 & d^P\end{bmatrix}\,,
  \]
  where we have suppressed the exponents $n$ to avoid clutter. By our choice of resolutions the
  entries of $z^\xi$ and $z^\eta$ lie in $\m^q$.  Put
  \[
    Z^\xi_i =
    \begin{bmatrix} 0 & z^\xi_i \\ 0 & 0 \end{bmatrix}\,, \qquad
    Z^\eta_i =
    \begin{bmatrix} 0 & z^\eta_i \\ 0 & 0 \end{bmatrix}\,,
  \]
  so that $D^\xi = D + Z^\xi$ and $D^\eta = D + Z^\eta$. Write $\pi \colon F_0 \to W^n$ for the
  augmentation.  By \cref{lem:numgens}, $\pi Z^\xi_1$ is a cocycle representing $\xi$, and
  $\pi Z^\eta_1$ is a cocycle representing $\eta$.

  The given $f \colon M_\xi \to M_\eta$ lifts to a chain map $\phi \colon F^\xi \to F^\eta$,
  and in particular $\phi_0 D^\xi_1 = D^\eta_1 \phi_1$.  Each component $\phi_i$
  is an endomorphism of $F_i = (Q_i)^n \oplus (P_i)^n$, but $\phi$ is not necessarily a chain
  map $F \to F$. We will approximate it by one in degrees $0$ and $1$, which will be all we need.

  Substituting $D^\xi_1 = D_1 + Z^\xi_1$ and $D^\eta_1 = D_1 + Z^\eta_1$ gives
  \begin{equation}
    \label{eq:rear}
    \delta(\phi_0,\phi_1) = \phi_0 D_1 - D_1 \phi_1 = Z^\eta_1 \phi_1 - \phi_0 Z^\xi_1\,,
  \end{equation}
  and the right-hand side lies in $\m^q \Hom_R(F_1,F_0)$. Since $q > c \geq c_0$,
  \cref{lem:AR}(a) gives $(s,t) \in \m^{q-c_0}(\End_R(F_0) \oplus \End_R(F_1))$ with
  $\delta(s,t) = \delta(\phi_0,\phi_1)$. Set
  \[
    \tilde \phi_0 = \phi_0 - s\,, \qquad \tilde \phi_1 = \phi_1 - t\,.
  \]
  Then $\delta(\tilde\phi_0,\tilde\phi_1) = 0$, that is,
  $\tilde\phi_0 D_1 = D_1 \tilde\phi_1$, so $\tilde\phi_0$ carries $\im D_1$ into itself and
  induces $g \colon W^n \to W^n$ with $g\pi = \pi\tilde\phi_0$.   Since $q>c_0$, we have $\tilde\phi_0 \equiv \phi_0 \pmod{\m}$,
  so $g$ agrees with $f$ modulo $\m$.

  Now substitute $\phi_0 = \tilde\phi_0 + s$ and $\phi_1 = \tilde\phi_1 + t$ into
  $\phi_0(D_1 + Z^\xi_1) = (D_1 + Z^\eta_1)\phi_1$. Using
  $\tilde\phi_0 D_1 = D_1\tilde\phi_1$, we obtain
  \[
    \tilde \phi_0 Z^\xi_1 - Z^\eta_1 \tilde \phi_1
    = (D_1 t - s D_1) + (Z^\eta_1 t - s Z^\xi_1)
    = -\delta(s,t) + (Z^\eta_1 t - s Z^\xi_1)
  \]
  as homomorphisms $F_1 \to F_0$. We compose with $\pi$ and compare classes in
  $\Ext^1_R(W^n,W^n)$.

  The class of $\pi(\tilde \phi_0 Z^\xi_1 - Z^\eta_1 \tilde \phi_1)$ is exactly
  $g\xi - \eta g$. Indeed, $g\xi$ is represented by $g\pi Z^\xi_1 = \pi\tilde\phi_0 Z^\xi_1$.
  Likewise, since $(\tilde\phi_0,\tilde\phi_1)$ lifts $g$ in degrees $0$ and $1$, the
  pullback $\eta g$ is represented by $\pi Z^\eta_1\tilde\phi_1$.

  On the other side, $\pi(D_1 t - s D_1) = -(\pi s)D_1$ is a coboundary, since $\pi D_1 = 0$.
  Hence $g\xi - \eta g$ is represented by the cocycle $\pi(Z^\eta_1 t - s Z^\xi_1)$. Its
  entries lie in $\m^{2q-c_0}$, because the entries of $z^\xi$ and $z^\eta$ lie in $\m^q$ and
  those of $s$ and $t$ lie in $\m^{q-c_0}$. Since $q > c$, we have $2q - c_0 \geq c_1$, so
  \cref{lem:AR}(b) gives
  \[
    g\xi - \eta g \in \m^{2q-c_0-c_1}\Ext^1_R(W^n,W^n) = \m^{2q-c}\Ext^1_R(W^n,W^n)\,. \qedhere
  \]
\end{proof}

We will need a few standard facts about Jacobson radicals.  Among other things, these will
allow us to show that if $\xi=\eta$ and $f$ is idempotent, then $g$ is idempotent modulo the
Jacobson radical of $\End_R(W^n)$.

\begin{lemma}
  \label{lem:radicals}
  Let $\Gamma$ be a module-finite $R$-algebra and $M$ a finitely generated $R$-module.
  \begin{enumerate}[\quad(i)]
  \item $\m\Gamma \subseteq J(\Gamma)$, the ring $\Gamma/\m\Gamma$ is a finite-dimensional
    $k$-algebra, and $J(\Gamma)^u \subseteq \m\Gamma$ for some $u \geq 1$. In particular
    $\Gamma/J(\Gamma)$ is finite-dimensional over $k$.
  \item If $h \in \End_R(M)$ satisfies $h(M) \subseteq \m M$, then $h \in J(\End_R(M))$.
  \item If $h \in \End_R(M)$ is such that $h \otimes_R k$ is surjective, then $h$ is an
    automorphism of $M$.
  \end{enumerate}
\end{lemma}

\begin{proof}
  (i) Let $y \in \m\Gamma$. Then $\Gamma(1-y) + \m\Gamma = \Gamma$, so $\Gamma(1-y) = \Gamma$ by
  NAK, and $1-y$ has a left inverse. Since $ry \in \m\Gamma$ for every $r \in \Gamma$, this
  shows $y \in J(\Gamma)$. The ring $\Gamma/\m\Gamma$ is finite-dimensional over $k$, hence
  Artinian, so its radical $J(\Gamma)/\m\Gamma$ is nilpotent.

  (iii) By NAK $h$ is surjective, and a surjective endomorphism of a finitely generated module over
  a commutative Noetherian ring is injective.

  (ii) For each $e \in \End_R(M)$ the map $(1-eh) \otimes_R k$ is the identity, so $1-eh$ is an
  automorphism by (iii). Hence $h \in J(\End_R(M))$.
\end{proof}

\begin{prop}
  \label{prop:idemp-jac}
  Assume $\xi = \eta$. 
  For $f$ and $g$ as in \cref{lem:comparison}, if $f$ is idempotent then the image of $g$ in
  $\End_R(W^n)/J(\End_R(W^n))$ is idempotent. If this image is $0$ or $1$, then $f$ is $0$ or
  $1$, respectively.
\end{prop}

\begin{proof}
    If $f$ is idempotent, then since $g$ agrees with $f$ modulo $\m$, we have
  $(g^2-g)(W^n) \subseteq \m W^n$, so $g^2 - g \in J(\End_R(W^n))$ by \cref{lem:radicals}(ii).
  Thus $g$ is idempotent modulo the Jacobson radical. If $g \in J(\End_R(W^n))$, then $1-g$ is
  invertible, so $(1-f) \otimes_R k = (1-g) \otimes_R k$ is bijective and $1-f$ is an
  automorphism by \cref{lem:radicals}(iii). Then $f(1-f)=0$ forces $f=0$. Applying the same
  argument to $1-g$ and $1-f$ gives the other case.
\end{proof}

For the rest of this section we assume that $U$ and $V$ are indecomposable modules whose
endomorphism rings $A$ and $B$ are ``nc-local'' rings, in the terminology
of~\cite{Leuschke-Wiegand:BOOK}, meaning that the quotients $\bar A = A/J_A$ and
$\bar B = B/J_B$ are division rings. This condition holds automatically if $R$ is Henselian.
It follows that
\[
  \End_R(W^n)/J( \End_R(W^n))
  \cong
  \begin{cases}
    \Mat_n (\bar B) \times \Mat_n(\bar A) & \text{ if } U\not \cong V \\
    \Mat_{2n}(\bar A) & \text{ if } U \cong V
  \end{cases}
\]
where we identify $V=U$ when they are isomorphic.

For $g \in \End_R(W^n)$, decompose $g$ along $W^n = V^n \oplus U^n$:
\[
  g =
  \begin{bmatrix}
    p & q \\ r & s 
  \end{bmatrix}\,.
\]
Denote by $\bar g$ its image modulo $J (\End_R(W^n))$, and write
\[
  \bar g =
  \begin{bmatrix}
    \bar p & \bar q \\ \bar r & \bar s 
  \end{bmatrix}\,,
\]
where $\bar q = \bar r = 0$ if $U \not \cong V$.

We would like to deduce from the congruence in \cref{lem:comparison} an equation involving only
the images of $p$ and $s$ modulo their respective Jacobson radicals.  For this we pass to a
suitable subquotient of $E$.  Let $c$ be as in \cref{lem:comparison}, fix $q > c$, and let $K$
and $L$ be $B$-$A$-subbimodules of $E = \Ext_R^1(U,V)$ such that
\[
  \m^{2q-c}E \subseteq K \subseteq L \subseteq \m^q E
\]
and the quotient $L/K$ is annihilated by both $J_A$ and $J_B$. For $\xi \in \Mat_n(L)$, denote by
$[\xi]$ its image in $\Mat_n(L/K)$.

\begin{lemma}
  \label{lem:residue-eqns}
  Let $\xi, \eta \in \Mat_n(L)$, let $f \colon M_\xi \to M_\eta$ be a homomorphism, and choose
  $g$ as in \cref{lem:comparison}. Then
  \[
    \bar p [\xi] = [\eta] \bar s\,.
  \]
  If $U \cong V$ then also
  \[
    \bar r [\xi] = [\eta]\bar r = 0\,.
  \]
  Assume moreover that $\bar r = 0$.
  \begin{enumerate}[\quad(i)]
  \item If $f$ is an isomorphism, then $\bar p$ and $\bar s$ are invertible.
  \item If $\xi =\eta$ and $f$ is an idempotent endomorphism, then $\bar p$ and $\bar s$ are idempotent. If
    both are $0$ then $f=0$, and if both are $1$ then $f=1$. 
  \end{enumerate}
\end{lemma}

\begin{proof}
  By \cref{lem:comparison},
  \[
    \begin{split}
      g\xi - \eta g
      &= \begin{bmatrix}-\eta r & p \xi -\eta s \\ 0 & r \xi\end{bmatrix} \\
      &\in \m^{2q-c} \Ext_R^1(W^n,W^n)\,.
    \end{split}
  \]
Reducing the upper-right block modulo $K$ gives $\bar p [\xi] = [\eta] \bar s$, since the
actions of $B$ and $A$ on $L/K$ factor through $\bar B$ and $\bar A$ respectively. When $U
\cong V$, reducing the diagonal blocks modulo $K$ gives $\bar r [\xi] = [\eta]\bar r = 0$.

Suppose now that $\bar r = 0$. If $f$ is an isomorphism, then $g \otimes_R k = f \otimes_R k$ is bijective, so $g$ is an
automorphism by \cref{lem:radicals}(iii). Hence $\bar g$ is invertible. As $\bar r = 0$,
\[
  \bar g = 
    \begin{bmatrix}
    \bar p & \bar q \\ 0 & \bar s 
  \end{bmatrix}\,,
\]
so $\bar p$ and $\bar s$ are invertible.

If instead $\xi=\eta$ and $f$ is idempotent, then by \cref{prop:idemp-jac} $\bar g$ is idempotent as
well. Comparing diagonal blocks in $\bar g^2 = \bar g$, we see that $\bar p$ and $\bar s$ are
idempotent. If both vanish then $\bar g ^2=0$, so $\bar g = 0$ and $f = 0$ by
\cref{prop:idemp-jac}. If both are $1$, apply the same argument to $1-f$ and $1-g$. 
\end{proof}

\section{Extensions with indecomposable ends}\label{sect:ends}

We continue to assume that $(R,\m,k)$ is a Noetherian local ring.  Let $U$ and $V$ be arbitrary
finitely generated modules and put $A=\End_R(U)$, $B=\End_R(V)$ and $E=\Ext_R^1(U,V)$. For each
$q \geq 0$ we filter the $B$-$A$-bimodule $T_q=\m^q E/\m^{q+1}E$ by the powers of the two
Jacobson radicals
\[
  \rad^i T_q = \sum_{j=0}^i  J_B^j T_q J_A^{i-j}\,.
\]
By \cref{lem:radicals}(i) we may choose $u,v \geq 1$ with $J_B^u \subseteq \m B$ and
$J_A^v \subseteq \m A$.  Since $\m T_q=0$, we have $\rad^{u+v-1}T_q=0$ for every $q$. Moreover,
both radicals annihilate each quotient $\rad^iT_q/\rad^{i+1}T_q$.

\begin{theorem}
  \label{prop:deep}
  Let $U$, $V$ be finitely generated $R$-modules with nc-local endomorphism rings and let
  $c \geq 0$ be as in \cref{lem:comparison}. Then every non-zero class in $\m^{c+1} \Ext_R^1(U,V)$
  has indecomposable middle term. Two non-zero classes in $\m^{c+1}\Ext_R^1(U,V)$ of different
  $\m$-adic orders have non-isomorphic middle terms.
\end{theorem}

\begin{proof}
  Let $\xi$ have order $q>c$ and choose $i$ largest so that the image of $\xi$ in $T_q$ belongs
  to $\rad^iT_q$. Let $L$ and $K$ be the preimages in $\m^q E$ of $\rad^iT_q$ and $\rad^{i+1}T_q$,
  respectively. Then $\m^{2q-c}E \subseteq \m^{q+1}E \subseteq K$, so \cref{lem:residue-eqns}
  applies, and $[\xi] \ne 0$ in $L/K$. Here $\bar p$ and $\bar s$ are elements of the division
  rings $\bar B$ and $\bar A$, respectively.

  For indecomposability take $\eta = \xi$ and an idempotent $f$ in \cref{lem:residue-eqns}. If $U
  \cong V$, $\bar r [\xi] = 0$ forces $\bar r = 0$. In either case $\bar p$ and $\bar s$ are
  idempotents in division rings, and $\bar p [\xi] = [\xi] \bar s$ forces both to be $0$ or
  both $1$, hence $f=0$ or $f=1$.

  For an isomorphism $f \colon M_\xi \to M_\eta$ where $\eta$ has higher order than $\xi$, we
  have $[\eta]=0$ in $L/K$, so \cref{lem:residue-eqns} gives $\bar p [\xi]=0$ and, when $U \cong V$,
  $\bar r [\xi] = 0$. Since $[\xi]\neq 0$ and $\bar A$, $\bar B$ are division rings, this
  forces $\bar p = 0$ and $\bar r = 0$, contradicting \cref{lem:residue-eqns}(i).
\end{proof}

\begin{cor}
  \label{cor:orders}
  Assume $U$ and $V$ have nc-local endomorphism rings. 
  If $\dim E \geq 1$, there are infinitely many pairwise non-isomorphic indecomposable middle
  terms of extensions of $U$ by $V$. 
\end{cor}

\begin{proof}
  By NAK the filtration $\{\m^q E\}_q$ is strictly descending, else $E$ would have finite
  length. Thus every $\m$-adic order occurs and we can apply \cref{prop:deep}.
\end{proof}

For fixed $U$, $V$, positive-dimensional $\Ext_R^1$ already guarantees infinitely many
isomorphism classes of middle terms~(\cite[Lemma
4.1]{Christensen-Piepmeyer-Striuli-Takahashi:2008},\cite[Theorem
7.11]{Leuschke-Wiegand:BOOK}). Striuli~\cite[Prop.~1.40]{Striuli:thesis} showed that for each
$X \not\cong U\oplus V$ there is an integer $q$ such that no extension class in $\m^q E$ has
middle term isomorphic to $X$.

\begin{remark}
  For fixed finitely generated modules $U$ and $V$, the $\m$-adic orders of two non-zero extension
  classes with isomorphic middle terms cannot be too far apart.  Indeed, suppose
  $M_\xi \cong M_\eta$ and $\eta \in \m^s E$. By~\cite[Theorem~1.2]{Striuli:2005}, the
  extension representing $\xi$ splits modulo $\m^s$.  Thus the quotient map $V \to V/\m^s V$
  extends to $M_\xi$, so that $\xi$ maps to zero in $\Ext_R^1(U,V/\m^s V)$. Hence $\xi$ is
  represented by a cocycle in $\m^s\Hom_R(P_1,V)$, and the Artin--Rees Lemma gives
  $\xi \in \m^{s-b}E$ for some $b$ independent of $\xi$, $\eta$ and $s$, provided $s \geq b$.
\end{remark}

The next lemma is well-known; versions appear in~\cite[Thm.~3]{Huneke-Leuschke:2002} and
\cite[Thm.~1.3]{Huneke-Leuschke:countable}.

\begin{lemma}\label{lem:singular-pair}
  Assume that $R$ is CM and let $\p \in \Spec R$ be a prime ideal such that $R_\p$ is not
  regular. There are indecomposable MCM modules $U$ and $V$ such that
  $\Ext_R^1(U,V)_\p \neq 0$.
\end{lemma}

\begin{proof}
   Put
  $d=\dim R$ and let $Z_d$ and $Z_{d+1}$ be the $d$th and $(d+1)$st syzygies of $R/\p$. Both
  are MCM by the Depth Lemma. The exact sequence
  \begin{equation}
    \label{eq:syzs}
    0 \to Z_{d+1} \to F_d \to Z_d \to 0\,,
  \end{equation}
  with $F_d$ free, cannot split upon localization at $\p$, else $\kappa(\p)$ would have finite
  projective dimension over $R_\p$. Thus $\Ext_R^1(Z_d,Z_{d+1})_\p \ne 0$, and the same holds
  for some indecomposable summands $U$ of $Z_d$ and $V$ of $Z_{d+1}$.
\end{proof}

\begin{cor}
  \label{cor:fixed-ends}
  A Henselian CM local ring with a non-isolated singularity admits infinitely many pairwise
  non-isomorphic indecomposable MCM extensions with fixed indecomposable end terms.
\end{cor}

\begin{proof}
  Choose a nonmaximal prime $\p$ with $R_\p$ not regular. By \cref{lem:singular-pair} there are
  indecomposable MCM modules $U$ and $V$ with $\dim \Ext_R^1(U,V) \geq \dim R/\p \geq 1$. Now
  apply \cref{cor:orders}.
\end{proof}

Under the hypotheses of \cref{cor:fixed-ends}, the existence of infinitely many pairwise
non-isomorphic indecomposable MCM modules of the same multiplicity already follows from
\cite[Theorem~3]{Huneke-Leuschke:2002}. The new contribution here is that they are all
extensions of the same two fixed end terms. 

\section{Extensions of arbitrarily large multiplicity}\label{sect:bcmt}

For the rest of the paper $R$ is a CM local ring.

Recall that $R$ is said to have \emph{bounded CM type} if there is a global bound
on the multiplicities of the indecomposable MCM $R$-modules. Since
$\mu_R(M) \leq \e_R(M) \leq \mu_R(M) \e_R(R)$ for all MCM modules $M$, it is equivalent to ask
for a global bound on the minimal numbers of generators of indecomposable MCM $R$-modules.

When $U$ and $V$ are MCM, the modules constructed in \cref{cor:orders} all have multiplicity
$\e_R(U)+\e_R(V)$. To obtain indecomposables of arbitrarily large multiplicity we consider
extensions of $U^n$ by $V^n$.

\begin{theorem}
  \label{thm:A}
  Let $U$ and $V$ be indecomposable MCM modules with nc-local endomorphism rings and put
  $E=\Ext_R^1(U,V)$, $A=\End_R(U)$ and $B=\End_R(V)$. Suppose that for arbitrarily large $q$
  the $B$-$A$-subbimodules of $\m^q E$ are not linearly ordered by inclusion. Then for every
  $n \geq 1$ there is a short exact sequence
  \[
    0 \to V^n \to M_n \to U^n \to 0
  \]
  with $M_n$ indecomposable. In particular, $R$ has unbounded CM type.
\end{theorem}

Recall that a module is \emph{uniserial} if its submodules are linearly ordered by
inclusion. Thus, if $R$ has bounded CM type, $\m^q E$ is uniserial as a $B$-$A$-bimodule
for all sufficiently large $q$.

The following lemma gives us a subquotient of $E$ to which we can apply
\cref{lem:residue-eqns}.

\begin{lemma}
  \label{lem:two-simples}
  Let $U$ and $V$ be finitely generated $R$-modules and put
  $E=\Ext_R^1(U,V)$, $A=\End_R(U)$ and $B=\End_R(V)$. Suppose that $\m^q E$ is not
  uniserial as a $B$-$A$-bimodule for arbitrarily large $q$. Then for arbitrarily large
  $q$ there are $B$-$A$-subbimodules $K$ and $L$ of $E$ such that
  \[
    \m^{q+2}E \subseteq K \subseteq L \subseteq \m^q E
  \]
  and $L/K$ is a direct sum of two simple bimodules. In particular, $L/K$ is annihilated
  by both $J_B$ and $J_A$.
\end{lemma}

\begin{proof}
  Put $E_r=\m^r E/\m^{r+2}E$. We first claim that if $E_r$ is uniserial as a
  $B$-$A$-bimodule for every $r \geq q$, then so is $\m^q E$.

  Let $M$ be a non-zero subbimodule of $\m^q E$. Choose $r \geq q$ largest with
  $M \subseteq \m^r E$ and consider the image of $M$ in $E_r = \m^r E/\m^{r+2} E$.
  This image is not contained in that of $\m^{r+1} E$, so must contain it. Hence
  \[
    \m^{r+1} E \subseteq M \subseteq \m^r E \qquad \text{modulo } \m^{r+2} E\,,
  \]
  and so
  \[
    \m^{r+1}E = (M \cap \m^{r+1}E) + \m^{r+2} E\,.
  \]
  By NAK we have $\m^{r+1} E \subseteq M$.

  Now for non-zero subbimodules $M$ and $N$, choose $r$ and $s$ largest with
  $M \subseteq \m^r E$ and $N \subseteq \m^s E$. If $r<s$ then $M$ contains $\m^s E$
  and thus contains $N$. Symmetrically, if $s<r$ then $N$ contains $M$. If $r=s$,
  then both $M$ and $N$ contain $\m^{r+2}E$, so we can compare them in $E_r$,
  which is uniserial by assumption.

  By the hypothesis and the claim, $E_q$ is not uniserial for arbitrarily large $q$.
  Fix such a $q$ and choose incomparable subbimodules $X,Y$ of $E_q$. Put $K_0=X\cap Y$.
  Then $(X+Y)/K_0=X/K_0\oplus Y/K_0$ is a direct sum of two non-zero bimodules of
  finite length. Let $S$ and $T$ be simple subbimodules of the respective summands
  and let $L_0$ be the preimage of $S\oplus T$ in $X+Y$. Let $L$ and $K$ be the
  preimages of $L_0$ and $K_0$ in $\m^q E$. Then
  \[
    \m^{q+2} E \subseteq K \subseteq L \subseteq \m^q E
  \]
  and $L/K \cong S \oplus T$.

  Finally, $J_B S$ is a subbimodule of $S$, so it is $0$ or $S$. As $S$ is finitely
  generated over $B$, $J_B S = S$ would force $S=0$ by NAK. Similarly
  $J_B T=S J_A=T J_A=0$.
\end{proof}

\begin{proof}[Proof of \cref{thm:A}]
  Fix $c$ as in \cref{lem:comparison}. By \cref{lem:two-simples} we can choose
  $q \geq c+2$ and subbimodules $K$ and $L$ of $E$ such that
  \[
    \m^{2q-c} E \subseteq \m^{q+2} E \subseteq K \subseteq L \subseteq \m^q E
  \]
  and $L/K \cong S \oplus T$ for simple bimodules $S$ and $T$.

  Lift non-zero elements $\bar\alpha \in S$, $\bar\beta \in T$ to $\alpha, \beta \in L$.
  For $n \geq 1$ let $I_n$ be the $n\times n$ identity matrix and $H_n$ the $n\times n$
  nilpotent Jordan block with $1$ on the superdiagonal and $0$ elsewhere. Set
  $\xi = \alpha I_n + \beta H_n \in \Mat_n(\m^qE)$, obtaining an extension
  \[
    \xi : \quad 0 \to V^n \to M_\xi \to U^n \to 0\,.
  \]
  We claim $M_\xi$ is indecomposable. Apply \cref{lem:comparison} to an idempotent
  $f \colon M_\xi \to M_\xi$ to obtain $g \colon W^n \to W^n$ agreeing with $f$
  modulo $\m$, such that
  \[
    g\xi - \xi g \in \m^{2q-c} \Ext_R^1(W^n,W^n)\,.
  \]
  By \cref{prop:idemp-jac} the image of $g$ is idempotent modulo the Jacobson radical
  of $\End_R(W^n)$. By \cref{lem:residue-eqns} we have
  $\bar p [\xi] = [\xi] \bar s$, that is,
  \begin{equation}
    \label{eq:Jordan}
    \bar p (\bar\alpha I_n + \bar\beta H_n) = (\bar\alpha I_n + \bar\beta H_n) \bar s
  \end{equation}
  in $\Mat_n(L/K)$. If $U \cong V$ we also have $\bar r(\bar\alpha I_n+\bar\beta H_n)=0$.

  We claim that $\bar r=0$ so that \cref{lem:residue-eqns}(ii) applies. If $U \not\cong V$ we
  have $\bar r=0$ automatically. If $U\cong V$, projecting
  $\bar r(\bar\alpha I_n+\bar\beta H_n)=0$ onto $S$ gives $\bar r_{ij}\bar\alpha=0$ for all
  $i,j$.  Since $\bar\alpha\neq 0$ and $\bar A$ is a division ring, $\bar r=0$. Thus
  \cref{lem:residue-eqns}(ii) implies that $\bar p$ and $\bar s$ are idempotent.

  Projecting \eqref{eq:Jordan} onto the two summands of $L/K \cong S \oplus T$ gives
  \[
    \begin{split}
      \bar p_{ij} \bar\alpha &= \bar\alpha \bar s_{ij} \\
      \bar p_{i,j-1} \bar\beta &= \bar\beta \bar s_{i+1,j}\,.
    \end{split}
  \]
  Here $\bar p_{i,0}=\bar s_{n+1,j}=0$. Since $\bar A$ and $\bar B$ are division rings and
  $\bar\alpha,\bar\beta$ are non-zero, the first equation gives $\bar p_{ij}=0$ if and only if
  $\bar s_{ij}=0$. Taking $j=1$ in the second gives $\bar s_{i+1,1}=0$ for $i<n$. Also
  $\bar p_{ij}=0$ if and only if $\bar p_{i+1,j+1}=0$ for $i,j<n$. It follows that each
  subdiagonal of $\bar p$ is zero, that is, $\bar p$ and $\bar s$ are upper-triangular.
  Moreover, the diagonal entries of $\bar p$ and $\bar s$ are either all zero or all non-zero.

  Since $\bar p$ and $\bar s$ are idempotent, the diagonal entries are idempotents in the
  division rings $\bar B$ and $\bar A$, so are either all $0$ or all $1$. If they are all $0$,
  then $\bar p$ and $\bar s$ are nilpotent, hence zero. If they are all $1$ then $1-\bar p$ and
  $1-\bar s$ are zero by the same argument, so $\bar p$ and $\bar s$ are identity matrices. By
  \cref{lem:residue-eqns}(ii) again, $f=0$ or $f=1$. Thus $M_\xi$ is indecomposable and has
  multiplicity $n(\e_R(U)+\e_R(V))$.
\end{proof}

\begin{cor}\label{cor:large}
  Let $U$ and $V$ be indecomposable MCM modules with nc-local endomorphism rings. If
  $\dim \Ext_R^1(U,V) \geq 2$, then for every $n \geq 1$ there is an indecomposable MCM module
  which is an extension of $U^n$ by $V^n$.
\end{cor}

\begin{proof}
  If $\m^q E$ is uniserial for all sufficiently large $q$, so is its quotient $T_q$.
  Each such $T_q$ is cyclic as a $B$-$A$-bimodule, since a uniserial module of finite
  length has a unique maximal sub-bimodule. Also $R$ acts centrally on $E$ so $T_q$
  is a $B\otimes_R A^{\text{op}}$-module. Thus
  \[
    \ell_R(T_q) \leq \dim_k ((B\otimes_R A^{\text{op}})/
    \m(B\otimes_R A^{\text{op}})).
  \]
  Hence $\ell_R(E/\m^q E)$ grows at most linearly in $q$, contrary to $\dim E \geq 2$.
  Now apply \cref{thm:A}.
\end{proof}

\begin{cor}\label{cor:dim}
  Let $R$ be a Henselian CM local ring of bounded CM type. Then for every pair of
  indecomposable MCM modules $U,V$ the $B$-$A$-subbimodules of $\m^q E$ are linearly
  ordered by inclusion for all sufficiently large $q$, and $\dim E \leq 1$
  if $E \ne 0$.
\end{cor}

\begin{proof}
  Both assertions follow from \cref{thm:A,cor:large}.
\end{proof}

\begin{theorem}
  \label{thm:B}
  Let $R$ be a Henselian CM local ring of bounded CM type. Then the singular locus of
  $R$ is at most one-dimensional. That is, $R_\p$ is a regular local ring for every
  $\p \in \Spec R$ with $\dim R/\p >1$.
\end{theorem}

\begin{proof}
  If $\p \in \Spec R$ is such that $R_\p$ is not regular, choose $U,V$ as in
  \cref{lem:singular-pair}. Then $\dim R/\p \leq \dim \Ext_R^1(U,V) \leq 1$ by
  \cref{cor:dim}.
\end{proof}

\section{Wild Cohen-Macaulay type}\label{sect:wild}

In \cref{thm:A} we used two linearly independent elements of a subquotient of $E$ to construct indecomposable
modules of arbitrarily large multiplicity. With three such elements we can, under additional
hypotheses, encode pairs of matrices up to simultaneous similarity. The construction of
indecomposable modules over Artinian pairs in~\cite{Leuschke-Wiegand:BOOK} uses a similar
comparison of coefficients.

We follow~\cite{Crabbe-Leuschke:2011} in our definition of \emph{wild CM type}, with the
additional requirement that representation embeddings be faithful and $k$-linear.

\begin{definition}
  \label{def:wild}
  Let $k$ be an infinite field and $R$ a local $k$-algebra.  We say that $R$ has \emph{wild CM
    type} if for every finite-dimensional $k$-algebra $\Lambda$ (not necessarily commutative),
  there exists a \emph{representation embedding} from $\mod \Lambda$ to $\MCM(R)$, that is, a
  faithful $k$-linear exact functor preserving non-isomorphism and indecomposability.
\end{definition}

It follows from~\cite[Example 3]{Crabbe-Leuschke:2011}, which is essentially in
\cite{Gelfand-Ponomarev:1969}, that it suffices to find a representation embedding from the
category of finite-dimensional modules over the non-commutative polynomial ring
$k\langle x,y\rangle$.

\begin{theorem}
  \label{thm:D}
  Assume that $R$ is a Henselian CM local ring with coefficient
  field $k$.  Let $U$ and $V$ be indecomposable MCM $R$-modules, and assume that the natural
  maps from $k$ to the division rings $\bar A$ and $\bar B$ are both isomorphisms. If
  $\dim \Ext_R^1(U,V) \geq 2$ then there is a representation embedding
    \[
    \mod_{\textrm{fd}}k \langle x,y\rangle \to \MCM(R)\,
  \]
  taking $n$-dimensional modules to extensions of $U^n$ by $V^n$. In particular if $k$ is
  algebraically closed and the singular locus of $R$ has dimension at least $2$, then $R$ has
  wild CM type.
\end{theorem}

\begin{proof}
  Let $c$ be as in \cref{lem:comparison}, and consider the filtration of $T_q$ introduced in
  \cref{sect:ends}. Since $\dim E \geq 2$, the lengths of the $T_q$ are unbounded, whereas the
  number of layers in the filtration is bounded independently of $q$. Thus for some $q>c$ and
  some $i$ the layer $\rad^i T_q/\rad^{i+1}T_q$ contains three $k$-linearly independent
  elements $\bar\alpha,\bar\beta,\bar\gamma$.  Let $L$ and $K$ be the preimages in $\m^q E$ of
  $\rad^iT_q$ and $\rad^{i+1}T_q$, respectively, so that
  \[
    \m^{2q-c}E \subseteq \m^{q+1}E \subseteq K \subseteq L \subseteq \m^q E
  \]
  and $L/K$ is annihilated by both $J_A$ and $J_B$. Lift
  $\bar\alpha,\bar\beta,\bar\gamma$ to $\alpha,\beta,\gamma \in L$.

  An $n$-dimensional $k\langle x,y\rangle$-module consists of an $n$-dimensional $k$-vector
  space $H$ and two endomorphisms $X$ and $Y$ of $H$. Choosing a basis for $H$, we would like
  to associate to $(H,X,Y)$ the middle term of the extension
  \[
    \xi = \alpha I_n + \beta X + \gamma Y \in \operatorname{Mat}_n(L),
  \]
  just as in the proof of \cref{thm:A}. To do this functorially we return to the construction
  in \cref{lem:numgens}.

  By \cref{lem:numgens} we can choose chain maps $z^\alpha,z^\beta,z^\gamma$ corresponding to
  $\alpha,\beta,\gamma$, respectively, with components $P_i \to Q_{i-1}$ having entries in
  $\m^q$. Given $(H,X,Y)$, form the complex with free modules $(Q_i \oplus P_i) \otimes_k H$
  and differentials
  \[
    D_i^H =
    \begin{bmatrix}
      d_i^Q \otimes 1_H &
      z^\alpha_i \otimes 1_H + z^\beta_i \otimes X + z^\gamma_i \otimes Y \\
      0 & d_i^P \otimes 1_H
    \end{bmatrix}.
  \]
  Since $d_{i-1}^Q z^\alpha_i + z^\alpha_{i-1} d_i^P = 0$, and similarly for $\beta$ and
  $\gamma$, we have $D_{i-1}^H D_i^H = 0$.  Set $\calf(H,X,Y) = \cok D_1^H$. As in
  \cref{lem:numgens}, the subcomplex $Q \otimes_k H$ and quotient complex $P \otimes_k H$ give
  a short exact sequence
  \begin{equation}
    \label{eq:wild-extension}
    0 \to V \otimes_k H \to \calf(H,X,Y) \to U \otimes_k H \to 0,
  \end{equation}
  which, upon choosing a basis for $H$, is the extension $\xi$ above.

  A homomorphism $h \colon (H,X,Y) \to (H',X',Y')$ is just a $k$-linear map
  $h \colon H \to H'$ such that $hX = X'h$ and $hY = Y'h$. Thus
  \[
    (1 \otimes h)D_i^H = D_i^{H'}(1 \otimes h),
  \]
  so that $1 \otimes h$ induces a homomorphism
  \[
    \calf(h) \colon \calf(H,X,Y) \to \calf(H',X',Y').
  \]
  This defines a $k$-linear functor $\calf$, and \eqref{eq:wild-extension} is natural in
  $(H,X,Y)$. Furthermore $\calf$ is faithful, since the restriction of $\calf(h)$ to
  $V \otimes_k H$ is $1_V \otimes h$.

  Given a short exact sequence of finite-dimensional $k\langle x,y\rangle$-modules, we obtain a
  commutative diagram with columns \eqref{eq:wild-extension} and exact top and bottom rows,
  since we are tensoring over a field. The middle row is a complex by functoriality, hence is
  exact by the Nine Lemma. Thus $\calf$ is exact.

  It remains to show that $\calf$ preserves non-isomorphism and indecomposability. For this we
  return to \cref{lem:residue-eqns}.  Suppose now that $\calf(H,X,Y) \cong
  \calf(H',X',Y')$. Comparing multiplicities in \eqref{eq:wild-extension} we see that
  $\dim_k H = \dim_k H' = n$, say. Choosing bases for $H$ and $H'$, put
  \[
    \xi = \alpha I_n + \beta X + \gamma Y
    \qquad\text{and}\qquad
    \eta = \alpha I_n + \beta X' + \gamma Y'.
  \]
  Let $M_\xi$ and $M_\eta$ be the middle terms of these extensions.
  Apply \cref{lem:residue-eqns} to an isomorphism $f \colon M_\xi \to M_\eta$.
  We get
  \begin{equation}
    \label{eq:wild}
    \bar p(\bar\alpha I_n + \bar\beta X + \bar\gamma Y)
    = (\bar\alpha I_n + \bar\beta X' + \bar\gamma Y')\bar s.
  \end{equation}
  Since $\bar A = \bar B = k$ via the natural maps, both actions on $L/K$ are that of $k$, so
  we can compare coefficients of $\bar\alpha,\bar\beta,\bar\gamma$ in \eqref{eq:wild} to get
  \[
    \bar p = \bar s,\qquad
    \bar p X = X'\bar p,\qquad
    \bar p Y = Y'\bar p.
  \]
  If $U \cong V$, comparing coefficients of $\bar\alpha$ in
  \[
    \bar r(\bar\alpha I_n + \bar\beta X + \bar\gamma Y) = 0
  \]
  gives $\bar r = 0$, while if $U \not\cong V$ we have $\bar r = 0$ automatically. Thus
  $\bar p$ is invertible by \cref{lem:residue-eqns}(i), and gives an isomorphism of
  $k\langle x,y\rangle$-modules $(H,X,Y) \cong (H',X',Y')$.

  Suppose $(H,X,Y)$ is indecomposable and let $f$ be an idempotent endomorphism of
  $M_\xi$. Taking $\eta = \xi$ in \eqref{eq:wild}, the same argument gives $\bar r = 0$ and
  $\bar p = \bar s$ commuting with both $X$ and $Y$. By \cref{lem:residue-eqns}(ii), $\bar p$
  is idempotent, hence is either 0 or 1 by indecomposability of $(H,X,Y)$. Another application
  of \cref{lem:residue-eqns}(ii) gives $f=0$ or $f=1$. Thus $\calf$ is a representation
  embedding.

  Finally, suppose that $k$ is algebraically closed and that the singular locus of $R$ has
  dimension at least two.  Choose $\mathfrak p$ with $R_\p$ not regular and
  $\dim R/\mathfrak p \geq 2$. \cref{lem:singular-pair} gives indecomposable MCM modules $U$
  and $V$ with $\dim \Ext_R^1(U,V) \geq 2$. The division rings $\bar A$ and $\bar B$ are
  finite-dimensional over $k$ by \cref{lem:radicals}(i), hence equal to $k$ since $k$ is
  algebraically closed.
\end{proof}

Drozd~\cite[Conj.~14.1(3)]{Drozd:2000} and
Drozd-Greuel-Kashuba~\cite[Conj.~8.1(3)]{Drozd-Greuel-Kashuba:2003} state a geometric version of
\cref{thm:D} as a conjecture for completed Cohen-Macaulay singularities of algebraic varieties over a
field of characteristic zero.


\def\cprime{$'$} \def\polhk#1{\setbox0=\hbox{#1}{\ooalign{\hidewidth
  \lower1.5ex\hbox{`}\hidewidth\crcr\unhbox0}}}
\providecommand{\bysame}{\leavevmode\hbox to3em{\hrulefill}\thinspace}
\providecommand{\MR}{\relax\ifhmode\unskip\space\fi MR }
\providecommand{\MRhref}[2]{%
  \href{http://www.ams.org/mathscinet-getitem?mr=#1}{#2}
}
\providecommand{\href}[2]{#2}

\end{document}